\documentclass[11pt]{article}
\newcommand{\PAPER}[1]{#1}
\newcommand{\LIPICSv}[1]{}

\title{Cutting Circles and Parabolas into Fewer Pseudosegments}

\PAPER{
\usepackage{times,fullpage,amsmath,amsthm,amssymb,xurl,hyperref,graphicx, booktabs,comment}
\hypersetup{%
   breaklinks,%
   colorlinks=true,%
   urlcolor=[rgb]{0.25,0.0,0.0},%
   linkcolor=[rgb]{0.5,0.0,0.0},%
   citecolor=[rgb]{0,0.2,0.445},%
   filecolor=[rgb]{0,0,0.4},
   anchorcolor=[rgb]={0.0,0.1,0.2}%
}

\newtheorem{theorem}{Theorem}[section]
\newtheorem{lemma}[theorem]{Lemma}

\newtheorem{observation}[theorem]{Observation}

\author{Timothy M. Chan\thanks{
  Siebel School of Computing and Data Science, University of Illinois at Urbana-Champaign
  (tmc@illinois.edu)} 
  \and Da Wei Zheng \thanks{
Institute of Science and Technology Austria (ISTA), Klosterneuburg, Austria (dzheng@ista.ac.at). This research was supported by  the Austrian Science Fund (FWF) under grant DOI 10.55776/Z422.
For open access purposes, the authors have applied a CC BY public copyright license to any author-accepted manuscript version arising from this submission.}}

}

\LIPICSv{

\usepackage{xurl,hyperref,graphicx, booktabs,comment, makecell}

\usepackage[utf8]{inputenc}

\usepackage{microtype,hyperref,graphicx}
   \hypersetup{%
      breaklinks,%
      colorlinks=true,%
      urlcolor=[rgb]{0.25,0.0,0.0},%
      linkcolor=[rgb]{0.5,0.0,0.0},%
      citecolor=[rgb]{0,0.2,0.445},%
      filecolor=[rgb]{0,0,0.4},
      anchorcolor=[rgb]={0.0,0.1,0.2}%
   }

\author{Timothy M. Chan}{Siebel School of Computing and Data Science, University of Illinois at Urbana-Champaign, USA}{tmc@illinois.edu}{https://orcid.org/0000-0002-8093-0675}{}
\author{Da Wei Zheng}{Institute of Science and Technology Austria (ISTA), Klosterneuburg, Austria}{dzheng@ista.ac.at}{https://orcid.org/0000-0002-0844-9457}{}

\titlerunning{}
\authorrunning{T.\,M. Chan and D.\,W. Zheng}

\Copyright{Timothy M. Chan and Da Wei Zheng}



\renewcommand{\paragraph}[1]{\subparagraph*{#1}}

}

\newtheorem{fact}[theorem]{Fact}
\newtheorem{problem}[theorem]{Problem}

\newcommand{\R}{\mathbb{R}}
\newcommand{\eps}{\varepsilon}
\newcommand{\OO}{\widetilde{O}}
\newcommand{\OOO}{O^*}
\newcommand{\seg}{\mathop{\rm seg}}

\begin{document}

\maketitle

\begin{abstract}
We prove that any arrangement of $n$ circles or of $n$ parabolas in the plane
can be cut into $O(n^{13/9+\varepsilon})$ pseudosegments for any constant $\varepsilon>0$, improving the previous bound
of $O(n^{3/2})$.  This leads to improved results for a number
of problems in combinatorial geometry 
(e.g., point--curve incidences for parabolas/circles,
multiple faces in arrangements of parabolas/circles,
$k$-levels of parabolas/circular arcs,
kinetic Euclidean minimum spanning trees, etc.), 
as well as improved data structures for circular range stabbing.
\end{abstract}

\subsection*{AI Disclosure}

ChatGPT Astra-6.2 was run for ten hours in a custom harness to generate the first mathematical result to beat the exponent of $3/2$ on November 9, 2026. Further optimization of the exponent was done in collaboration with Astra. The authors spent a significant amount of effort rewriting the proof to improve the presentation and simplify the exposition of the result. The authors take responsibility for the final manuscript.

\section{Introduction}

We study the problem of cutting $n$ curves in the plane into as few pseudosegments as possible, where a family of pseudosegments consists of Jordan arcs, any two of which intersect at most once.

Cutting curves into pseudosegments is one of the most fundamental tools for tackling combinatorial and computational problems about arrangements of curves.
It allows techniques for line and segment arrangements to be applied to more general curve families. This has led to 
many applications in combinatorial geometry, 
including point--curve
incidence bounds \cite{AronovS02}, the complexity of multiple faces in curve arrangements~\cite{AgarwalAS03, AgarwalNPPSS04, SharirZ17,Zahl19},
the complexity of $k$-levels in curve arrangements~\cite{Chan05}, and
bounds on the number of changes in parametric and kinetic minimum spanning trees~\cite{KatohTI95,Dey98,Chan03}.  It also has algorithmic applications to semialgebraic range searching~\cite{AgarwalS05,ChanCZ24,AgarwalES26biclique,AgarwalES26}, which is central to computational geometry~\cite{AgarwalSURVEY16,MatousekSURVEY94}. Finding good worst-case upper bounds on the number of cuts is essential in these applications. An improved bound on cuts would lead to both improved combinatorial bounds and algorithms/data structures for these problems.

\begin{table}[htbp]
\centering
\small
\renewcommand{\arraystretch}{1.15}
\begin{tabular}{@{}lll@{}}
\toprule
Planar curve type & Bound & Reference \\
\midrule

\textbf{Abstract} & & \\
\addlinespace

Pseudoparabolas
& $O(n^{5/3})$; $\Omega(n^{4/3})$
& \cite{TamakiT98} \\

Pseudocircles/pseudoparabolas 
& $O(n^{8/5})$
& \cite{PinchasiR03,AgarwalNPPSS04} \\

Pseudocircles/pseudoparabolas
& $O(n^{3/2}\log n)$
& \cite{MarcusT06} \\

Pseudocircles/pseudoparabolas
& $O(n^{3/2})$
& \cite{JanzerJMT2025} \\

Pairwise-intersecting pseudocircles/pseudoparabolas
& $O(n^{4/3})$
& \cite{AgarwalNPPSS04} \\

\midrule
\textbf{Algebraic} & & \\
\addlinespace

Circles
& $O(n^{3/2+\varepsilon})$
& \cite{AronovS02} \\

Univariate degree-$S$ polynomials
& $O\bigl(n^{2-1/(3\cdot 2^{S-2})}\bigr)$
& \cite{Chan03} \\

\shortstack{3-parameter algebraic pseudoparabolas/pseudocircles \\
\qquad (e.g., parabolas and circles)}
& $O\bigl(n^{3/2}(\log n)^{O(\alpha(n)^s)}\bigr)$
& \cite{AgarwalNPPSS04} \\

Algebraic curves of constant degree $D$
& $O\bigl(n^{3/2}\log^{O(1)}n\bigr)$
& \cite{SharirZ17} \\
\bottomrule
\end{tabular}
\medskip

\caption{
Selected history of combinatorial bounds on cutting (pseudo)circles and (pseudo)parabolas into pseudosegments. Note that all results for pseudocircles and pseudoparabolas also apply to planar circles and parabolas. 
In the 3-parameter algebraic pseudoparabola/pseudocircle bound, $\alpha(n)$ 
denotes the slow-growing inverse Ackermann function, and the parameter $s$ is a constant depending on the algebraic representation (e.g., $s=2$ for parabolas and circles).}
\label{tab:curve-cutting}
\end{table}

\subsection{Prior results}

Tamaki and Tokuyama~\cite{TamakiT98} initiated the study of
cutting curves into pseudosegments when each pair of curves intersects at most twice.
In particular, they studied \emph{pseudoparabolas},
which are graphs of continuous functions on $\mathbb{R}$,
and \emph{pseudocircles}, which are simple closed Jordan curves.
They showed that the minimum number of resulting pseudosegments is proportional to the size of a packing of lenses, i.e., a maximum collection of lenses with nonoverlapping arc boundaries. 
Constructing a graph $G$ where the vertices are the curves and the edges are lenses, \cite{TamakiT98} showed that $G$ is $K_{3,4}$-free for any packing of pseudoparabolas. By a standard application of the K\H{o}v\'{a}ri--S\'{o}s--Tur\'{a}n theorem~\cite{KST1954}, this gives an $O(n^{5/3})$ bound on the number of lenses in the packing.

Through the years, three different approaches have all converged to the improved exponent of $3/2$ for parabolas and circles, suggesting $n^{3/2}$ as a natural barrier. (See Table~\ref{tab:curve-cutting} for a select history of results.)

\begin{enumerate}
    \item \textbf{Excluding self-crossing 4-cycles.}
Agarwal, Nevo, Pach, Pinchasi, Sharir, and Smorodinsky~\cite{AgarwalNPPSS04} bound lens packings by a more careful analysis of the graph $G$.
These graphs admit drawings satisfying a parity version of
excluding self-crossing $C_4$ subgraphs: any two edges belonging to a
common 4-cycle cross an even number of times.
Pinchasi and Radoi\v{c}i\'{c}~\cite{PinchasiR03} showed that an
$n$-vertex topological graph with this property has
$O(n^{8/5})$ edges, which gives the same bound on the number of
cuts needed for pseudoparabolas and pseudocircles.
Marcus and Tardos~\cite{MarcusT06} improved the graph bound to
$O(n^{3/2}\log n)$, and Janzer, Janzer, Methuku, and
Tardos~\cite{JanzerJMT2025} subsequently improved it to
$O(n^{3/2})$, with corresponding improvements to the
lens packing and cutting bounds.
The exponent $3/2$ is optimal for this graph-theoretic
formulation, since even graphs containing no $C_4$ can have
$\Omega(n^{3/2})$ edges. 

\LIPICSv{\smallskip}
    \item \textbf{Algebraic parameter space decomposition.} 
    A curve from a 3-parameter algebraic family can be represented by a point in 3D parameter space, and the set of curves intersecting a fixed curve twice is a semialgebraic region in 3D. 
    Agarwal, Nevo, Pach, Pinchasi, Sharir, and Smorodinsky \cite{AgarwalNPPSS04} decomposed the parameter space with cuttings to reduce to the case of completely intersecting bipartite families, i.e., a collection of $n$ red curves and $n$ blue curves, where each red curve intersects every blue curve. These completely intersecting families have lenses that can be eliminated with $O(n^{4/3})$ cuts. 
    In particular, using a cutting produces $O(r^3)$ subproblems each containing $O(n/r^3)$ points and crossed by the boundary of $O(n/r)$ semialgebraic regions, with $O(n^{4/3})$ many cuts to eliminate completely intersecting bipartite families that are not captured in any subproblem.
    Swapping the roles of points and regions (swapping red with blue) and applying another cutting yields a recurrence of the form $T(n) = O(r^6)(T(n/r^4) + O(n^{4/3}))$, which solves to $T(n) = O^*(n^{3/2})$.\footnote{
    Throughout this paper, the $\OO$ notation hides polylogarithmic factors, and the $\OOO$ notation hides $n^{o(1)}$ factors.
    }

    \LIPICSv{\smallskip}
    \item \textbf{Polynomial partitioning to eliminate depth cycles.}
    A third approach by Sharir and Zahl \cite{SharirZ17} lifted algebraic planar curves of degree at most $D$ into 3D\@.
    A smooth arc represented as $y=f(x)$ is lifted to a 3D curve $(x,f(x), f'(x))$ (an analogous lift exists for general algebraic curves). 
    For every lens in 2D, the two slopes swap order at the endpoints of the lens, so these lifted curves form a z-coordinate depth cycle in 3D. 
    Eliminating these depth cycles eliminates all the lenses. This elimination is performed using the polynomial partitioning method of Guth and Katz \cite{Guth15, GuthK15}, where a degree-$q$ polynomial creates $O(q^3)$ cells each of which intersects $O(n/q^2)$ curves. An additional $O(nq^2)$ cuts handle depth cycles that are not contained in a single cell. The recurrence $T(n) = O(q^3)T(n/q^2) + O(nq^2)$ again solves to $T(n) = \OOO(n^{3/2})$.
\end{enumerate}

\subsection{Our result}

We obtain the first upper bound to break the $n^{3/2}$ barrier
for cutting arbitrary families of circles or families of parabolas into pseudosegments.

\begin{theorem}\label{thm:main}
Any arrangement of $n$ circles or parabolas in $\R^2$ can be cut into $\OOO(n^{13/9})=O(n^{1.445})$ pseudosegments.
\end{theorem}

Our proof builds on the approach of 
Agarwal, Nevo, Pach, Pinchasi, Sharir, and Smorodinsky \cite{AgarwalNPPSS04}
by partitioning the 3D parameter space into cells.
At the same time, we also partition the original 2D space into vertical slabs.
The novelty lies in understanding the interactions between the 2D decomposition and the 3D decomposition, by studying a certain \emph{curve--slab--cell graph}.
We bound the size of a lens packing in terms of a \emph{degree} parameter (roughly, the number of blue curves that form a lens with a red curve in a slab).
A finer decomposition into slabs would lower the degree, but would increase the number of 
vertices in this graph.  We balance different costs with a careful choice of parameters.  
(As we will need to bound the number of 3D cells intersecting a line, we will
use the polynomial partitioning method~\cite{Guth15, GuthK15} for the 3D decomposition.)

To make the exposition more accessible, we first present a proof of a 
weaker bound of $O(n^{1.483})$ in Section~\ref{sec:first}, aiming to just break 
the $n^{3/2}$ barrier.  This proof is relatively simple and already illustrates the major key ideas.  
The final proof in Section~\ref{sec:improve} develops these ideas further to obtain the exponent $13/9$, and requires more intricate
calculations.

\subsection{Applications}

Many consequences follow from our result.  For example, we immediately obtain an improvement of 
the previous, 2-decade-old bound~\cite{AronovS02} on the
number of incidences between $n$ points and $n$ circles in the plane
(from $O(n^{15/11})=O(n^{1.364})$ to $O^*(n^{61/45})= O(n^{1.356})$);
an improvement of the previous, 2-decade-old bound \cite{Chan05,Chan08a} on the
combinatorial complexity of $k$-levels in arrangements of parabolas
(from $\OO(nk^{1/2})$ to $O^*(nk^{13/27})= O^*(nk^{1.482})$);
an improved bound on the number of combinatorial changes in the Euclidean
minimum spanning tree of $n$ linearly moving points (from $O(n^{2.667})$ to $O(n^{2.63})$);
and improved space/query-time tradeoffs for 2D range stabbing data structures~\cite{ChanCZ24}.
See Section~\ref{sec:applications} for more information.

\section{Preliminaries}

If two curves $r$ and $b$ intersect twice, the
\emph{lens} $\lambda(r,b)$ refers to the portion of $r\cup b$ between
their two intersection points.
A set $\Lambda$ of lenses is \emph{nonoverlapping} if no two lenses in $\Lambda$
share a nonzero-length arc.
As observed by Tamaki and Tokuyama~\cite{TamakiT98}, bounding the
minimum number of cuts to turn $n$ parabolas into pseudosegments  reduces to 
 bounding the maximum size of a set of nonoverlapping lenses formed by $n$ parabolas (up to $\OO(1)$ factors).
The latter in turn reduces to the following bichromatic version of the problem:

\begin{problem}[Red--blue lens packing] \label{prob:lenses}
Let $R$ be a set of $n$ red parabolas in $\R^2$, and 
$B$ be a set of $n$ blue parabolas in $\R^2$, where all curves in $R$
are above all curves in $B$ at $x=-\infty$.
Bound the maximum size of a set of nonoverlapping lenses formed by pairs in $R\times B$.
\end{problem}

If the above bichromatic problem has a bound of $f(n)$,
then the original monochromatic problem has a bound of $f'(n)$, where
$f'(n)\le 2f'(n/2)+O(f(n))$ by a simple divide-and-conquer argument, which solves to
$f'(n)=\OO(f(n))$.

We may assume that the input parabolas are in general position (as we can create two copies of each parabola, perturbed slightly upward and downward).

\subsection{Exclusion of $K_{3,d}$}

Tamaki and Tokuyama~\cite{TamakiT98} obtained the first subquadratic result for the problem by proving the following geometric fact:

\begin{fact}\label{fact:K34}
Let $R$ be a set of $n$ red (pseudo)parabolas in $\R^2$, and 
$B$ be a set of $n$ blue (pseudo)parabolas in $\R^2$, where all curves in $R$
are above all curves in $B$ at $x=-\infty$.
Let $\Lambda$ be a set of nonoverlapping lenses formed by pairs in $R\times B$.
Define a bipartite graph $G(R,B,\Lambda)$ with left (red) vertex set $R$
and right (blue) vertex set $B$,
where we place an edge between $r$ and $b$ if
$\lambda(r,b)\in\Lambda$.

Then $G(R,B,\Lambda)$ does not contain $K_{3,d}$ as a subgraph for some constant $d$.
\end{fact}

Tamaki and Tokuyama then obtained an $O(n^{5/3})$ bound for Problem~\ref{prob:lenses} by applying the following well-known (easy) fact from extremal graph theory (with $n_R=n_B=n$ and $c=3$):

\begin{fact}[K\H{o}v\'{a}ri--S\'{o}s--Tur\'{a}n Theorem~\cite{KST1954}] \label{fact:K2c}
Let $G$ be a bipartite graph with $n_R$ left (red) vertices and $n_B$ right (blue) vertices.
If $G$ does not contain $K_{c,d}$ as a subgraph for constants $c$ and $d$,
then the number of edges of $G$ is at most
\[ O(n_B+ n_B^{1-1/c} n_R).
\]
\end{fact}

To obtain a better bound, we will use a variant of the above fact:

\begin{observation}\label{obs:K34}
Let $G$ be a bipartite graph with $n_R$ left (red) vertices 
and $n_B$ right (blue) vertices.
If $G$ does not contain $K_{3,d}$ as a subgraph for some constant $d$,
then the number of edges of $G$ is at most
$O(n_B + \sqrt{k} Z)$, or better still,
\[ O(n_B + \sqrt{n_B\cdot \sqrt{k}Z}), \]
where $k$ is the maximum degree of the red vertices,
and $Z$ is the number of pairs of distinct red vertices $(r,r')\in R\times R$ such 
that $r$ and $r'$ have a common blue neighbor. 
\end{observation}
\begin{proof}
For each red vertex $r$, let $N_1(r)$ be the set of blue neighbors of $r$,
let $N_2(r)$ be the set of red neighbors of $N_1(r)$, excluding $r$, and let $G_r$ be the subgraph of 
$G$ induced by $N_2(r)\cup N_1(r)$.

Observe that $G_r$ does not contain $K_{2,d}$.  Thus,  
the number of edges in $G_r$ is at most $O(|N_1(r)|+\sqrt{|N_1(r)|}|N_2(r)|)$
by Fact~\ref{fact:K2c}.
The sum over all $r$ is at most $O(\sum_r (|N_1(r)|+\sqrt{k}|N_2(r)|))\le O(n_B + \sqrt{k}Z)$.
Every edge $rb$ in $G$ is counted $\deg(b)-1$ times.
We have thus proved $\sum_b \deg(b)(\deg(b)-1) = O(n_B+\sqrt{k}Z)$, i.e., $\sum_b\deg(b)^2=O(n_B+\sqrt{k}Z)$.
The first bound follows immediately, and the second bound follows from the Cauchy--Schwarz inequality.
\end{proof}

\subsection{Lifting and partitioning in 3D}

To obtain a better bound, we will also exploit the fact that a parabola can be represented by 3 parameters, i.e.,
can be mapped to a point in 3D\@.
More precisely,
for each red parabola $r\in R$ with equation $y=r_0x^2+ r_1x+ r_2$,
define the red point $\phi(r)=(r_0,r_1,r_2)\in\R^3$.
For each blue parabola $b\in B$,
define the blue surface $\psi(b) = \{\phi(r): \mbox{$r$ is a parabola touching $b$ at exactly one point}\}\subset \R^3$, which is semialgebraic of constant description complexity (the precise equation is not important\footnote{
If $b$ is $y=b_0x^2+ b_1x+ b_2$, then
$\psi(b)=\{(r_0,r_1,r_2)\in\R^3: (r_1-b_1)^2=4(r_0-b_0)(r_2-b_2)\}$.
}).
If $r_0> b_0$, then $r$ and $b$ intersect twice in 2D iff  the point $\phi(r)$ is below the surface $\psi(b)$ in 3D.

For a lens $\lambda(r,b)$, let $\seg(\phi(r),\psi(b))$ denote the vertical line
segment from the red point $\phi(r)$ up to a point on the blue surface $\psi(b)$. 
The top endpoint of $\seg(\phi(r),\psi(b))$ is $\phi(\widehat{r})$, where $\widehat{r}$ is
the upwardly shifted copy of $r$ touching $b$.
Call the $x$-coordinate of the tangent point between $\widehat{r}$ and $b$ the
\emph{critical $x$-value} of the lens $\lambda(r,b)$ (it is the $x$-coordinate at which
$r$ and $b$ have the same slope, and lies between the $x$-coordinates of the
two intersection points).

We will use well-known \emph{polynomial partitioning} techniques~\cite{Guth15,GuthK15} to decompose
3D space (see also \cite{AronovS18,AgarwalMS13,MatousekP15,AgarwalAEZ21,ChanCZ24} for applications of these algebraic techniques):

\begin{fact}\label{fact:decomp}
Consider $n$ points and $n$ semialgebraic surfaces of constant description complexity in $\R^3$.
Given a parameter $q\le n$, there exists
a partition of $\R^3$ into $O(q^3)$ disjoint
cells such that\footnote{(iii) is implied by (iv).}
\begin{quote}
\begin{enumerate}
\item[\rm (i)] each cell's interior contains at most $n/q^3$ of the given points,
\item[\rm (ii)] each cell's interior intersects at most $n/q$ of the given surfaces, 
\item[\rm (iii)] each line intersects at most $O(q)$ cells' interiors, and
\item[\rm (iv)] the cell boundaries are contained in the zero set of a degree-$O(q)$ polynomial.
\end{enumerate}
\end{quote}
\end{fact}

\subsection{Easier special cases}

We note some special cases for which the $\OO(n^{3/2})$ upper bound is known to be improvable.

The following pairwise-intersecting case was proved by 
Agarwal, Nevo, Pach, Pinchasi, Sharir, and Smorodinsky~\cite{AgarwalNPPSS04}:\footnote{
Technically, the paper~\cite[Lemma~3.3]{AgarwalNPPSS04} only stated
an $O(n^{4/3})$ bound, but
it is straightforward to adapt their proof to obtain the bound in the unbalanced case.
}

\begin{fact}\label{fact:pairwise:intersect}
Let $R$ be a set of $n_R$ red (pseudo)parabolas in $\R^2$, 
$B$ be a set of $n_B$ blue (pseudo)parabolas in $\R^2$, and $\Lambda$ a set of nonoverlapping lenses formed by pairs in $R\times B$.
Suppose every red curve $r\in R$ intersects every blue curve $b\in B$ twice.
Then
\[ |\Lambda|\ \le\ \OOO(n_R^{2/3}n_B^{2/3} + n_R+n_B).
\]
\end{fact}

The next fact concerns the special case when the red parabolas can be represented by 2 parameters, i.e., can be lifted to a 2D surface in $\R^3$.  It also essentially follows from known techniques of 
Agarwal, Nevo, Pach, Pinchasi, Sharir, and Smorodinsky~\cite{AgarwalNPPSS04}; the adaptation is straightforward and so we defer the proof to the appendix. 
Our solution for the general case will make use of this special-case result.

\begin{fact}\label{fact:2param}
Let $R$ be a set of $n_R$ red parabolas in $\R^2$, and 
$B$ be a set of $n_B$ blue parabolas in $\R^2$, where all curves in $R$
are above all curves in $B$ at $x=-\infty$.
Let $\Lambda$ be a set of nonoverlapping lenses formed by pairs in $R\times B$.
If $\phi(R)$ is contained in a semialgebraic surface $\tau\subset\R^3$ of constant description complexity,
then 
\[ |\Lambda|\ \le\ \OOO(n_R^{3/5}n_B^{4/5} + 
n_R+n_B).
\]
\end{fact}

The following special case also follows from existing techniques and will be used later in Section~\ref{sec:improve} to further improve our bound.  See again the appendix for a proof.

\begin{fact}\label{fact:triangle}
Let $R$ be a set of $n_R$ red (pseudo)parabolas in $\R^2$, and 
$B$ be a set of $n_B$ blue (pseudo)parabolas in $\R^2$.
Let $\Lambda$ be a set of nonoverlapping lenses formed by pairs in $R\times B$.
Suppose each red curve $r\in R$ is mapped to a point $\phi(r)\in\R^2$ and
each blue curve $b\in B$ is mapped to a triangle $W(b)\subset\R^2$ such that
(i) if $\phi(r)\in W(b)$, then $r$ and $b$ intersect twice, and (ii)~if $\lambda(r,b)\in\Lambda$, then $\phi(r)\in W(b)$.
Then
\[ |\Lambda|\ \le\ \OOO(n_R^{2/3}n_B^{2/3} + n_R+n_B).
\]
\end{fact}

\section{Cutting Parabolas: First Solution}
\label{sec:first}

Let $R$ be a set of $n_R$ red parabolas in $\R^2$, and 
$B$ be a set of $n_B$ blue parabolas in $\R^2$, where all curves in $R$
are above all curves in $B$ at $x=-\infty$.
Let $\Lambda$ be a set of nonoverlapping lenses formed by pairs in $R\times B$.
We want to bound $|\Lambda|$.
The proof will involve simultaneously decomposing the original 2D space
and decomposing the 3D lifted space.  In this section, we warm up by proving a weaker 
$O^*(n^{43/29}) < O(n^{1.483})$ bound,
which is sufficient to illustrate the key new ideas.

We start with a decomposition of the original 2D space.\footnote{The decomposition is actually 1-dimensional, as it will only depend on
$x$-coordinates.}  
Let $\Sigma$ be a partition of $\R^2$ into disjoint vertical slabs.
Define a bipartite graph $G_\Sigma(R,B,\Lambda)$ which we will call the \emph{curve--slab graph}:
the left (red) vertices are curve--slab pairs $(r,\sigma)\in R\times\Sigma$, 
the right (blue) vertices are curve--slab pairs $(b,\sigma)\in B\times\Sigma$,
and we place an edge between $(r,\sigma)$ and $(b,\sigma)$ if the lens
$\lambda(r,b)\in\Lambda$ has critical $x$-value in the slab $\sigma$.  (There are no edges between $(r,\sigma)$ and $(b,\sigma')$ if $\sigma\neq\sigma'$.)
We remove all isolated vertices from this graph.

\subsection{A degree-sensitive bound}\label{sec:deg}

Let $N_B$ be the number of blue vertices in the curve--slab graph $G_\Sigma(R,B,\Lambda)$, and
let $k$ be the maximum degree of the red vertices in $G_\Sigma(R,B,\Lambda)$. 
In this subsection,
we will bound $|\Lambda|$ in terms of these two parameters $N_B$ and $k$.

To this end, we use a decomposition of the 3D lifted space.
Apply Fact~\ref{fact:decomp} recursively to the points in $\phi(R)$ and surfaces in $\psi(B)$ for $\ell$ levels with a sufficiently large constant $q$.
For each $i\in\{0,\ldots,\ell\}$,
let $Q_i=q^i$ and $\Gamma_i$ be the collection of disjoint cells at the $i$-th level, covering $\R^3$.  Cells in $\Gamma_i$ are contained in cells in $\Gamma_{i-1}$, and
$\Gamma_i$ has $O(Q_i^{3+\eps})$ cells for an arbitrarily small constant $\eps>0$, satisfying the following properties:\footnote{
The extra $Q_i^\eps$ factors are due to constant-factor blow-up:
$O(1)^i=O(1)^{\log_q Q_i}=Q_i^{O(1/\log q)}\le Q_i^\eps$, by making $q$
a sufficiently large constant.
}
\begin{quote}
\begin{enumerate}
\item[(i)] each cell's interior contains at most $n_R/Q_i^3$ red points in $\phi(R)$,
\item[(ii)] each cell's interior intersects at most $n_B/Q_i$ surfaces in $\psi(B)$, 
\item[(iii)] each line intersects at most $O(Q_i^{1+\eps})$ cells' interiors, and
\item[(iv)] each cell's boundary is contained in the union of the zero sets of $\OO(1)$ degree-$O(q)$ polynomials.
\end{enumerate}
\end{quote}

Let $Q=Q_\ell$ and $\Gamma=\Gamma_\ell$ (the leaf cells).  
Call $\lambda(r,b)\in\Lambda$ a \emph{leaf lens} if 
$\seg(\phi(r),\psi(b))$ is contained in the interior of a leaf cell of $\Gamma$, and a \emph{non-leaf lens} otherwise.

\subsubsection{Leaf lenses}

We first bound the number of leaf lenses in $\Lambda$ (this is the most novel part of the entire proof).
To this end,
define a bipartite graph $G_{\Sigma,\Gamma}(R,B,\Lambda)$, which we will call the \emph{curve--slab--cell} graph:
the left (red) vertices are curve--slab--cell triples $(r,\sigma,\gamma)\in R\times\Sigma\times\Gamma$, 
the right (blue) vertices are curve--slab--cell triples $(b,\sigma,\gamma)\in B\times\Sigma\times\Gamma$,
and we place an edge between $(r,\sigma,\gamma)$ and $(b,\sigma,\gamma)$ if 
$\lambda(r,b)\in\Lambda$ has critical $x$-value in the 2D slab $\sigma$, and  
$\seg(\phi(r),\psi(b))$ is contained in the interior of the 3D leaf cell $\gamma$.  (There are no edges between $(r,\sigma,\gamma)$ and $(b,\sigma',\gamma')$ if $\sigma\neq\sigma'$ or $\gamma\neq\gamma'$.) We remove all isolated vertices from this graph.

\begin{figure}
\centering\includegraphics[scale=0.8]{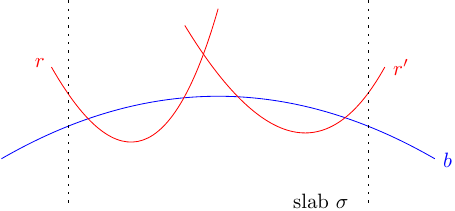}
\caption{If the lenses $\lambda(r,b)$ and $\lambda(r',b)$ do not overlap and have critical $x$-values in a slab $\sigma$, then $r$ and $r'$ must have an intersection point in $\sigma$.}\label{fig:slab}
\end{figure}

We show that the curve--slab--cell graph satisfies the following key combinatorial bounds:

\begin{lemma}[Key lemma]\label{lem:key} In the curve--slab--cell graph $G_{\Sigma,\Gamma}(R,B,\Lambda)$,
\begin{quote}
\begin{enumerate}
\item[\rm (a)] there are $O((N_B Q+n_BQ^2)\cdot Q^\eps)$ blue vertices, 
\item[\rm (b)] the maximum degree of the red vertices is at most $k$, and
\item[\rm (c)] the number of pairs of red vertices
with a common blue neighbor is $O(n_R^2/Q^{3-\eps})$.
\end{enumerate}
\end{quote}
\end{lemma}
\begin{proof}\

\begin{enumerate}
\item[(a)]
For each blue--slab pair $(b,\sigma)$,
define 
\[ \psi(b,\sigma)=\{\phi(r): \mbox{parabola $r$ touches $b$ at exactly one point which
lies in $\sigma$}\}.
\]
Then $\psi(b,\sigma)$ is a portion of the surface $\psi(b)$ bounded by 2 lines
$\ell^-(b,\sigma)$ and $\ell^+(b,\sigma)$ in 3D 
(since $\phi$ maps the parabolas tangent to $b$ at a fixed point to a line in 3D,
as the tangency constraint yields two linear equations over the 3 coefficients of the parabola).

Consider a blue vertex $(b,\sigma,\gamma)\in B\times\Sigma\times\Gamma$.
We first consider the case that $\ell^-(b,\sigma)$ or $\ell^+(b,\sigma)$ intersects the interior of $\gamma$.
There are $N_B$ choices for the pair $(b,\sigma)$,
and for each $(b,\sigma)$, there are $O(Q^{1+\eps})$ choices of $\gamma$,
since a line intersects the interiors of at most $O(Q^{1+\eps})$ cells of $\Gamma$ by (iii).
The total number of choices is $\OO(N_B Q^{1+\eps})$.

Next suppose that $\ell^-(b,\sigma)$ and $\ell^+(b,\sigma)$ do not intersect the interior of $\gamma$.
Suppose there is another blue vertex $(b,\sigma',\gamma)$.
Say that $(b,\sigma,\gamma)$ is adjacent to some red vertex $(r,\sigma,\gamma)$,
and $(b,\sigma',\gamma)$ is adjacent to some red vertex $(r',\sigma',\gamma)$.
If $\phi(\widehat{r})$ and $\phi(\widehat{r'})$ lie in the same connected component  of $\psi(b)\cap\gamma$, then $\sigma = \sigma'$.
There are $O(Q^{3+\eps})$ choices for $\gamma$, and for each $\gamma$, 
there are $O(n_B/Q)$ choices of $b$, since the surface $\psi(b)$ intersects the interior of $\gamma$, and for each $\gamma$ and $b$, there are $O(1)$ choices of $\sigma$, since
there are $\OO(1)$ connected components of $\psi(b)\cap\gamma$
by (iv) of the degree sensitive bound of Section~\ref{sec:deg}.
The total number of choices is $O(Q^{3+\eps}\cdot n_B/Q)=O(n_BQ^{2+\eps})$.

\LIPICSv{\smallskip}
\item[(b)] Trivial.

\LIPICSv{\smallskip}
\item[(c)]
Suppose the red vertices $(r,\sigma,\gamma), (r',\sigma,\gamma)\in R\times\Sigma\times\Gamma$ 
are both adjacent to a blue vertex $(b,\sigma,\gamma)\in B\times\Sigma\times\Gamma$.
Then $r$ and $r'$ must have an intersection point in the 2D slab $\sigma$, since
$\lambda(r,b)$ and $\lambda(r',b)$ do not overlap (see Figure~\ref{fig:slab}).
There are $O(Q^{3+\eps})$ choices of $\gamma$, and for each $\gamma$, there
are $O((n_R/Q^3)^2)$ choices for $(r,r')$, and for a fixed $(r,r')$, there are
at most 2 choices for $\sigma$, since there are at most two intersection points of $r$ and $r'$.
The total number of choices is $O(Q^{3+\eps}\cdot (n_R/Q^3)^2)=O(n_R^2/Q^{3-\eps})$.\qedhere
\end{enumerate}
\end{proof}

The number of leaf lenses in $\Lambda$ is equal to
the number of edges in $G_{\Sigma,\Gamma}(R,B,\Lambda)$, which by Observation~\ref{obs:K34}
(with $n_B$ replaced by $O((N_B Q+n_BQ^2)\cdot Q^\eps)$ and $Z=O(n_R^2/Q^{3-\eps})$) is at most
\[ O((N_BQ +n_BQ^2 + \sqrt{k} n_R^2/Q^3)\cdot Q^\eps).
\]

\subsubsection{Non-leaf lenses}
We next bound the number of non-leaf lenses in $\Lambda$ (this part is more standard).
Consider a non-leaf lens $\lambda(r,b)\in\Lambda$.
There exists an $i\in\{1,\ldots,\ell\}$ such that
$\seg(\phi(r),\psi(b))$ intersects the boundary of a cell $\gamma_{i}\in\Gamma_{i}$ containing $\phi(r)$
but is contained in the interior of its parent cell $\gamma_{i-1}\in\Gamma_{i-1}$.
\emph{Assign} the lens $\lambda(r,b)\in\Lambda$ to the cell $\gamma_{i}$.
Define a red parabola $\widetilde{r}$ such that $\phi(\widetilde{r})$ is the 
lowest intersection point of $\seg(\phi(r),\psi(b))$ with the boundary of $\gamma_{i}$,
which lies on $\OO(1)$ 2D surfaces (since $q$ is a constant).
Note that $\widetilde{r}$ is an upwardly shifted copy of $r$ that still intersects
$b$, and
the $x$-projection of the modified lens $\lambda(\widetilde{r},b)$ is contained 
in the $x$-projection of the lens $\lambda(r,b)$.
Thus, the modified lenses remain nonoverlapping.
By Fact~\ref{fact:2param}, the number of lenses assigned to $\gamma_{i}$
is at most $\OOO((n_R/Q_{i}^3)^{3/5}(n_B/Q_{i-1})^{4/5} 
+ n_R/Q_i^3 + n_B/Q_{i-1})$.
The total over all $O(Q_{i}^{3+\eps})$ cells $\gamma_{i}\in\Gamma_{i}$ is
\[ \OOO((n_R^{3/5}n_B^{4/5}Q_i^{2/5} 
+  n_R + n_B Q_i^2)\cdot Q_i^\eps).
\]
Summing over all logarithmically many indices $i$ and adding the bound on leaf lenses, we obtain the following total. 

\begin{lemma}\label{lem:degree}
If the curve--slab graph $G_\Sigma(R,B,\Lambda)$ has $N_B$ blue vertices and 
the maximum degree of its red vertices is $k$, then for any $Q\ge 1$,
\[ |\Lambda|\ \le\ \OOO((N_B Q + n_BQ^2 + \sqrt{k} n_R^2/Q^3 + n_R^{3/5}n_B^{4/5}Q^{2/5} 
+ n_R)\cdot Q^\eps).\]
\end{lemma}

\subsection{Putting it all together}\label{sec:together}

We now use Lemma~\ref{lem:degree} to bound $|\Lambda|$ without degree constraints.
Intuitively, if we use a finer partitioning into slabs, we would lower the degree $k$ but would increase the number of blue-slab pairs $N_B$, but if we use a coarser partitioning, we can lower the latter but increase the former.  The idea is to use a hierarchy of slab partitions and assign each lens to an appropriate level so that
we can upper-bound both parameters.

Let $n=n_R=n_B$.
Build a binary tree of $O(|\Lambda|)$ vertical slabs of height $O(\log n)$, where the root is the entire plane $\R^2$, each
leaf contains one critical $x$-value of the lenses of $\Lambda$, and the slab of a node is the disjoint union
of the slabs of its two children.
Let $\Sigma_j$ be the collection of all the slabs at the $j$-th level of the tree.

Fix a parameter $k$ to be chosen later.  \emph{Assign} each lens $\lambda(r,b)\in\Lambda$ to the slab $\sigma\in\Sigma_j$
with the smallest (i.e., topmost) level $j$, such that the critical $x$-value of $\lambda(r,b)$ lies in $\sigma$,
and $(r,\sigma)$ or $(b,\sigma)$ has degree at most $k$
in the curve--slab graph $G_{\Sigma_j}(R,B,\Lambda)$.
We say that $\lambda(r,b)$  is \emph{red-light} if the degree of $(r,\sigma)$ is at most
the degree of $(b,\sigma)$ in $G_{\Sigma_j}(R,B,\Lambda)$, and \emph{blue-light} otherwise.

Let $\Lambda_j$ be the subset of all red-light lenses assigned to slabs in $\Sigma_j$.
Note that the curve--slab graph $G_{\Sigma_j}(R,B,\Lambda_j)$ has at most
$O(|\Lambda|/k + n)$ blue vertices,
because for each such blue vertex $(b,\sigma)$,
there are at least $k$ lenses defined by $b$ that have critical $x$-values in the parent of $\sigma$
(the extra $O(n)$ term accounts for the case when $\sigma$ is the root slab).
Furthermore, the maximum degree of the red vertices in the curve--slab graph $G_{\Sigma_j}(R,B,\Lambda_j)$
is at most $k$, by definition of $\Lambda_j$.
By Lemma~\ref{lem:degree} (with $N_B=O(|\Lambda|/k + n)$), 
\[ |\Lambda_j|\ \le\ \OOO((|\Lambda|Q/k + nQ^2 + \sqrt{k} n^2/Q^3  + n^{7/5}Q^{2/5})\cdot Q^\eps).\]
Summing over all logarithmically many indices $j$ and handling the blue-light lenses similarly (by
swapping red and blue and negating the $y$-coordinates) yields
\[ |\Lambda|\ \le\ \OOO((|\Lambda|Q/k + nQ^2 + \sqrt{k} n^2/Q^3  +  n^{7/5}Q^{2/5})\cdot Q^\eps).
\]
Setting $Q=k^{1-2\eps}$ yields
\[ |\Lambda|\ \le\ \OOO(( nk^2+ n^2/k^{5/2} + n^{7/5}k^{2/5})\cdot k^{O(\eps)}).
\]
Setting $k=n^{6/29}$ (to balance the second and third terms) yields an upper bound of $\OOO(n^{43/29+O(\eps)})= O(n^{1.483})$.

\section{Cutting Parabolas: Further Improvement}\label{sec:improve}

We describe how to improve the upper bound further.
The strategy is to reuse the framework to solve the 2-parameter special case better,
which yields a stronger replacement to Fact~\ref{fact:2param}.

\subsection{The 2-parameter special case: An improved degree-sensitive bound}

We first modify the method in Section~\ref{sec:deg} in the special case when
$\phi(R)$ is contained in a 2D surface $\tau\subset\R^3$ of constant description complexity. 
(This part requires one major new idea, if we care about optimizing the final exponent: a clever redefinition 
of leaf vs.\ non-leaf lenses, which enables a better bound on the number of blue vertices in the curve--slab--cell graph.)

We may assume that each vertical line intersects the surface $\tau$ in at most one point (by decomposing $\tau$ into $O(1)$ pieces).
We modify $\Gamma_i$ to partition the 2D surface $\tau$ into cells.
The number of cells is now $O(Q_i^{2+\eps})$ (instead of $O(Q_i^{3+\eps})$).
The number of red points inside each cell is at most $n_R/Q_i^2$ (instead of $n_R/Q_i^3$).
The number of blue surfaces intersecting each cell's interior is still at most $n_B/Q_i$.
Furthermore, the vertical lift of any line in $\R^2$ intersects at most $O(Q_i^{1+\eps})$ cells' interiors.

Consider a blue curve--slab pair $(b,\sigma)\in B\times\Sigma$.
Define a region 
\[ W_\tau(b,\sigma) = \{\phi(r)\in\tau: \mbox{parabola $r$ intersects $b$ and $\lambda(r,b)$ has critical
$x$-value in $\sigma$}\}.
\]
The region is bounded by an arc of the blue curve $\psi(b)\cap\tau$, which we will denote by $\psi_\tau(b,\sigma)$, and the vertical lifts of
two lines (namely, the lines $\ell^-(b,\sigma)$ and $\ell^+(b,\sigma)$ defined in the proof of Lemma~\ref{lem:key}(a)).

We now call a lens $\lambda(r,b)\in\Lambda$ a \emph{leaf lens} if 
$\lambda(r,b)$ has critical $x$-value in some slab $\sigma\in\Sigma$, and 
the red point $\phi(r)$ lies in some leaf cell $\gamma\in\Gamma$, and
the blue arc $\psi_\tau(b,\sigma)$ intersects $\gamma$; it is a \emph{non-leaf lens} otherwise.

\subsubsection{Leaf lenses}

Redefine the curve--slab--cell graph $G_{\Sigma,\Gamma}(R,B,\Lambda)$, 
where we place an edge between $(r,\sigma,\gamma)$ and $(b,\sigma,\gamma)$ if 
$\lambda(r,b)\in\Lambda$ has critical $x$-value in the 2D slab $\sigma$, and 
the red point $\phi(r)$ lies in some leaf cell $\gamma\in\Gamma$, and the blue arc
$\psi_\tau(b,\sigma)$ intersects $\gamma$. We remove all isolated vertices from this graph.

\begin{lemma}[Modified key lemma]\label{lem:modkey} In the curve--slab--cell graph $G_{\Sigma,\Gamma}(R,B,\Lambda)$, 
\begin{quote}
\begin{enumerate}
\item[\rm (a)] there are $O(N_B+n_BQ^{1+\eps})$ blue vertices, 
\item[\rm (b)] the maximum degree of the red vertices is at most $k$, and
\item[\rm (c)] the number of pairs of red vertices
with a common blue neighbor is $O(n_R^2/Q^{2-\eps})$.
\end{enumerate}
\end{quote}
\end{lemma}
\begin{proof}\

\begin{enumerate}
\item[(a)] Consider a blue vertex $(b,\sigma,\gamma)\in B\times\Sigma\times\Gamma$.
We first consider the case that one of the endpoints of the blue arc $\psi_\tau(b,\sigma)$
is inside $\gamma$.
There are $N_B$ choices for the pair $(b,\sigma)$,
and for each $(b,\sigma)$, there are $O(1)$ choices of $\gamma$.
The total number of choices is $\OO(N_B)$.

Next suppose that no endpoints of the arc $\psi_\tau(b,\sigma)$
are inside $\gamma$.   
There are $O(Q^{2+\eps})$ choices for $\gamma$, and for each $\gamma$, 
there are $O(n_B/Q)$ choices of $b$, since the curve $\psi(b)\cap\tau$ intersects the interior of $\gamma$, and for each $\gamma$ and $b$, 
there are $O(1)$ choices of $\sigma$, since there are $O(1)$ connected components  of $\psi_\tau(b,\sigma)\cap\gamma$.
The total number of choices is $O(Q^{2+\eps}\cdot n_B/Q)=O(n_BQ^{1+\eps})$.

\LIPICSv{\smallskip}
\item[(b)] Trivial.

\LIPICSv{\smallskip}
\item[(c)] The argument is as before.
The total number of choices is $O(Q^{2+\eps}\cdot (n_R/Q^2)^2)=O(n_R^2/Q^{2-\eps})$.\qedhere
\end{enumerate}
\end{proof}

By Observation~\ref{obs:K34}, the number of leaf lenses in $\Lambda$ is now at most 
\begin{eqnarray*}
\lefteqn{O\left(\left(N_B + n_BQ + \sqrt{ (N_B+n_BQ)\cdot \sqrt{k} n_R^2/Q^2}\right)\cdot Q^\eps\right)}\\
&=& O((N_B + n_BQ + k^{1/4}n_RN_B^{1/2}/Q + k^{1/4}n_Rn_B^{1/2}/Q^{1/2})\cdot Q^\eps).
\end{eqnarray*}

\subsubsection{Non-leaf lenses}

We next bound the number of non-leaf lenses in $\Lambda$.  (This part also requires a new idea: because of the new definition of non-leaf lenses, we need to invoke Fact~\ref{fact:triangle}, as we will see.)

For each cell $\gamma_i\in\Gamma_i$,
let $R_{\gamma_i}$ be the subset of all red curves $r\in R$ with $\phi(r)\in\gamma_i$
and $B_{\gamma_i}^+$ be the subset of all blue curves $b\in B$ such that $\psi(b)$ is above $\gamma_i$
but intersects
the interior of the parent cell $\gamma_{i-1}\in\Gamma_{i-1}$ (the ones that are completely above can be handled by Fact~\ref{fact:pairwise:intersect}).
Every curve in $R_{\gamma_i}$ intersects every curve in $B_{\gamma_i}^+$.
By Fact~\ref{fact:pairwise:intersect},
the number of lenses of $\Lambda$ defined by $R_{\gamma_i}$ and
$B^+_{\gamma_i}$ is at most 
$O((n_R/Q_i^2)^{2/3}(n_B/Q_{i-1})^{2/3} + n_R/Q_i^2 + n_B/Q_{i-1})$.
The total over all $O(Q_i^{2+\eps})$ cells $\gamma_i\in\Gamma_i$ is
\[ \OOO((n_R^{2/3}n_B^{2/3} + n_R + n_B Q)\cdot Q^\eps).
\]

It remains to bound the number of non-leaf lenses $\lambda(r,b)\in \Lambda$ such that
$\psi(b)$ intersects the leaf cell $\gamma\in\Gamma$ containing $\phi(r)$.
Consider such a lens $\lambda(r,b)$, whose critical $x$-value lies in the slab $\sigma$.
By definition of a non-leaf lens, the arc $\psi_\tau(b,\sigma)$ must be outside the cell $\gamma$.

We can begin by taking the vertical decomposition  of the projection of $\gamma$ into $\OO(1)$ trapezoids (with upper and lower sides algebraic arcs) of constant description complexity (as each cell boundary is contained in the union of the zero sets of $\OO(1)$ degree-$O(q)$ polynomials), and handle the red points in every trapezoid separately. 
Within each trapezoid, the vertical projection of the region $W_\tau(b,\sigma)$ is effectively a wedge bounded by two lines (the nonlinear part of the boundary now disappears).
We can thus apply Fact~\ref{fact:triangle} (creating a new copy of a blue curve $b$ for each blue vertex $(b,\sigma)$ in the curve--slab graph) to each trapezoid, in order to bound the total number of such lenses for $\gamma$ by
$\OOO((n_R/Q^2)^{2/3} N_{B,\gamma}^{2/3} + n_R/Q^2 + N_{B,\gamma})$,
where $N_{B,\gamma}$ is the number of $(b,\sigma)$ pairs such that the vertical lift of
the line $\ell^-(b,\sigma)$ or $\ell^+(b,\sigma)$ intersects $\gamma$.
Note that $\sum_{\gamma\in\Gamma}N_{B,\gamma} = O(N_BQ^{1+\eps})$.  The total over all $O(Q^{2+\eps})$ leaf cells $\gamma\in\Gamma$ 
is (by H\"older's inequality)
\[ 
\OOO(((n_R/Q^2)^{2/3}(N_BQ)^{2/3}(Q^2)^{1/3} + n_R + N_BQ)\cdot Q^\eps)\ =\ 
\OOO((n_R^{2/3} N_B^{2/3} + n_R+N_BQ)\cdot Q^\eps).
\]

In total, we obtain the following:

\begin{lemma}\label{lem:degree:2param}
In the case when $\phi(R)$ is contained in a semialgebraic surface $\tau\subset\R^3$ of constant description complexity,
if the curve--slab graph $G_\Sigma(R,B,\Lambda)$ has $N_B$ blue vertices and 
the maximum degree of its red vertices is $k$, then for any $Q\ge 1$,
\[ |\Lambda|\ \le\ \OOO(((N_B + n_B)Q + k^{1/4}n_R N_B^{1/2}/Q + k^{1/4}n_R n_B^{1/2}/Q^{1/2} +  n_R^{2/3}(N_B+n_B)^{2/3} + n_R)\cdot Q^\eps).\]
In particular, setting $Q=\left(k^{1/4}n_R/(N_B+n_B)^{1/2}\right)^{1/2} +
\left( k^{1/4}n_R n_B^{1/2}/(N_B+n_B) \right)^{2/3} +1$ gives
\[ |\Lambda|\ \le\ \OOO((k^{1/8}n_R^{1/2}(N_B+n_B)^{3/4} +
k^{1/6}n_R^{2/3}n_B^{1/3}(N_B+n_B)^{1/3} + n_R^{2/3}(N_B+n_B)^{2/3} + N_B+n_B+n_R)\cdot Q^\eps).\]
\end{lemma}

\subsection{General case: An improved degree-sensitive bound}

For the general case, we return to the method in Section~\ref{sec:deg}.  (This part does not require any more new ideas, just careful calculations, which get more intricate.)

As before, the total number of leaf lenses is 
\[ O((N_BQ +n_BQ^2 + \sqrt{k} n_R^2/Q^3)\cdot Q^\eps).
\]

By using Lemma~\ref{lem:degree:2param} in place of Fact~\ref{fact:2param}, the total number of non-leaf lenses assigned to $\gamma_{i}\in\Gamma_{i}$ with
parent cell $\gamma_{i-1}$ 
is now 
\begin{eqnarray*}
&& \OOO((k^{1/8}(n_R/Q_i^3)^{1/2}(N_{B,\gamma_{i-1}}+n_B/Q_{i-1})^{3/4} + {}\\ && \qquad
k^{1/6}(n_R/Q_i^3)^{2/3}(n_B/Q_{i-1})^{1/3}(N_{B,\gamma_{i-1}}+n_B/Q_{i-1})^{1/3} + {}\\
&& \qquad (n_R/Q_i^3)^{2/3}(N_{B,\gamma_{i-1}}+n_B/Q_{i-1})^{2/3} + N_{B,\gamma_{i-1}}+n_B/Q_{i-1}+n_R/Q_i^3)\cdot Q^{O(\eps)}),
\end{eqnarray*}
where $N_{B,\gamma_{i-1}}$ is the number of blue vertices $(b,\sigma,\gamma_{i-1})$ in 
the curve--slab--cell graph $G_{\Sigma,\Gamma_{i-1}}(R,B,\Lambda)$.
Note that $\sum_{\gamma_{i-1}} N_{B,\gamma_{i-1}}$ is the total number of blue vertices 
in the curve--slab--cell graph $G_{\Sigma,\Gamma_{i-1}}(R,B,\Lambda)$, which is 
$O((N_B Q_{i-1} + n_B Q_{i-1}^2)\cdot Q_{i-1}^\eps)$ by Lemma~\ref{lem:key}(a).
The total over all $O(Q_i^{3+\eps})$ cells $\gamma_i\in\Gamma_i$ is (by H\"older's inequality)
\begin{eqnarray*}
&& \OOO((k^{1/8}(n_R/Q_i^3)^{1/2}(N_BQ_i+n_BQ_i^2)^{3/4}(Q_i^3)^{1/4} + {}\\&&\qquad
k^{1/6}(n_R/Q_i^3)^{2/3}(n_B/Q_{i-1})^{1/3}(N_BQ_i+n_BQ_i^2)^{1/3}(Q_i^3)^{2/3} + {}\\
&&\qquad (n_R/Q_i^3)^{2/3}(N_BQ_i+n_BQ_i^2)^{2/3}(Q_i^3)^{1/3} +  N_BQ_i+n_BQ_i^2+n_R)\cdot Q_i^{O(\eps)})\\[1ex]
&=& \OOO((k^{1/8}n_R^{1/2}N_B^{3/4} + k^{1/8}n_R^{1/2}n_B^{3/4}Q^{3/4} +
k^{1/6}n_R^{2/3}n_B^{1/3}N_B^{1/3}+k^{1/6}n_R^{2/3}n_B^{2/3}Q^{1/3} + {} \\ &&\qquad  n_R^{2/3}N_B^{2/3}/Q_i^{1/3} + n_R^{2/3}n_B^{2/3}Q^{1/3} + 
N_BQ + n_BQ^2 + n_R
)\cdot Q^{O(\eps)}).
\end{eqnarray*}
Recall that the old bound on the number of non-leaf lenses in Section~\ref{sec:deg} was
\[ \OOO((n_R^{3/5}n_B^{4/5}Q_i^{2/5} + n_R^{2/3}n_B^{2/3} +  n_R + n_B Q_i^2)\cdot Q_i^\eps).
\]
Now, $\min\{n_R^{2/3}N_B^{2/3}/Q_i^{1/3},\, n_R^{3/5}n_B^{4/5}Q_i^{2/5}\}$
is at most 
\[ (n_R^{2/3}N_B^{2/3}/Q_i^{1/3})^{6/11}  (n_R^{3/5}n_B^{4/5}Q_i^{2/5})^{5/11}\ =\ 
n_R^{7/11}n_B^{4/11}N_B^{4/11}.
\]
In total, we obtain the following:

\begin{lemma}\label{lem:degree:improved}
If the curve--slab graph $G_\Sigma(R,B,\Lambda)$ has $N_B$ blue vertices and 
the maximum degree of its red vertices is $k$, then for any $Q\ge 1$,
\begin{eqnarray*} |\Lambda|&\le& \OOO((N_B Q + n_BQ^2 + \sqrt{k} n_R^2/Q^3 + {}\\&&\qquad  k^{1/8}n_R^{1/2}N_B^{3/4} + k^{1/8}n_R^{1/2}n_B^{3/4}Q^{3/4} +
k^{1/6}n_R^{2/3}n_B^{1/3}N_B^{1/3}+k^{1/6}n_R^{2/3}n_B^{2/3}Q^{1/3} +{}\\&&\qquad  n_R^{7/11}n_B^{4/11}N_B^{4/11} +  n_R)\cdot Q^{O(\eps)}).
\end{eqnarray*}
\end{lemma}

\subsection{Putting it all together}

By following the method in Section~\ref{sec:together} and using Lemma~\ref{lem:degree:improved} in place of Lemma~\ref{lem:degree}
(with $N_B = O(|\Lambda|/k+n)$), we obtain
\begin{eqnarray*} |\Lambda| &\le& \OOO((|\Lambda|Q/k  + nQ^2 + \sqrt{k} n^2/Q^3 + 
n^{1/2}|\Lambda|^{3/4}/k^{5/8} + k^{1/8}n^{5/4}Q^{3/4} + 
 {}\\&&\qquad n|\Lambda|^{1/3}/k^{1/6} + k^{1/6}n^{4/3}Q^{1/3} + n|\Lambda|^{4/11}/k^{4/11} + n^{15/11})\cdot Q^{O(\eps)}).
\end{eqnarray*}
Setting $Q=k^{1-c\eps}$ for a sufficiently large constant $c$ yields
\begin{eqnarray*} 
|\Lambda| &\le& \OOO((nk^2 + n^2/k^{5/2} + n^{1/2}|\Lambda|^{3/4}/k^{5/8} + n^{5/4}k^{7/8} + {}\\&&\qquad n|\Lambda|^{1/3}/k^{1/6} + n^{4/3}k^{1/2} + n|\Lambda|^{4/11}/k^{4/11} + n^{15/11})\cdot k^{O(\eps)}).
\end{eqnarray*}
Setting $k=n^{2/9}$ 
yields
an upper bound of $\OOO(n^{13/9+O(\eps)})\le O(n^{1.445})$.
(Multiple terms attain the same exponent, so it seems difficult to improve the bound further with this approach.)
This completes the proof of Theorem~\ref{thm:main} for parabolas.

\section{Cutting Circles}

We can adapt the proofs from the previous sections to handle arrangements of circles (of possibly different radii), since circles still have a 3-parameter representation, and the family is closed under vertical shifts.

More precisely, divide each circle into its upper half and lower half.
Each upper half can be extended to a curve from $x=-\infty$ to $x=\infty$, by
adding near-vertical downward extensions at the two endpoints; call this a \emph{type-1} curve.
Each lower half can be extended to a curve from $x=-\infty$ to $x=\infty$, by
adding near-vertical upward extensions at the two endpoints; call this a 
\emph{type-2} curve.
The resulting arrangement is still a pseudoparabola arrangement.

We may assume all red curves in $R$ have the same type, and all blue curves in $B$ have the same type (since there are only 4 possible pairs of types).
For a red curve $r\in R$ corresponding to a half-circle
with center $(r_1,r_2)$ and radius $r_0$, define the 
red point $\phi(r)=(r_0,r_1,r_2)$.
For a blue curve $b\in B$, define the blue surface $\psi(b)$ as before,
which still has constant description complexity.
Shifting a red curve vertically upward in 2D still corresponds to moving the mapped point upward in 3D\@. 
In the proof of Lemma~\ref{lem:key}(a),
$\ell^-(b,\sigma)$ and $\ell^+(b,\sigma)$
are curves in 3D, but (iii) still holds for curves of constant
description complexity.
The vertical projections of $\ell^-(b,\sigma)$ and $\ell^+(b,\sigma)$ are still
lines (since circles touching a fixed circle at a fixed point have centers lying on a common line), and so the improvement in Section~\ref{sec:improve} still applies.
(Actually, by re-parameterization,  $\ell^-(b,\sigma)$ and $\ell^+(b,\sigma)$ can be turned into lines.)
The rest of the proofs need no change.
Thus, Theorem~\ref{thm:main} holds for circles.

\section{Applications} \label{sec:applications}

In this section, we mention several consequences from our results.
Below, let $\rho$ be a number for which any family of $n$ circles (or parabolas) can be cut into $O(n^\rho)$ pseudosegments.

\paragraph{Incidences and multiple faces.}
A well-known theorem of Szemer\'edi and Trotter~\cite{SzemerediT83} states that the maximum number of \emph{incidences} between $m$ points and $n$ lines (or pseudolines) in the plane is $\Theta(m^{2/3}n^{2/3}+m+n)$.  The analogous question for points and curves has been a fundamental topic of research in combinatorial geometry.  For example, the problem for unit circles in the balanced $m=n$ case is equivalent to Erd\H os' unit distance problem, for which an improvement to the longstanding $O(n^{4/3})$ upper bound has recently been announced by OpenAI~\cite{OpenAI26unitdist}.

Aronov and Sharir \cite{AronovS02} considered the case of arbitrary circles.  Their work \cite[Proof of Theorem 4.3]{AronovS02}
essentially showed that the number of incidences between $m$ points and $n$ circles (or parabolas) in the plane is upper-bounded by $O(m^{\frac{6\rho-6}{9\rho-8}} n^{\frac{7\rho-6}{9\rho-8}} +m^{2/3}n^{2/3} +m+n)$. 
(The result follows by cutting the curves into pseudosegments and applying an intersection-sensitive version of the Szemer\'edi--Trotter bound
for points and pseudosegments.)
Our new exponent $\rho$ immediately improves their previous, 2-decade-old bound of
$O(m^{6/11} n^{9/11} +m^{2/3}n^{2/3} +m+n)$ to
$O^*(m^{8/15}n^{37/45} +m^{2/3}n^{2/3}+ m+n )$.
In the balanced $m=n$ case, the improvement is from $O(n^{15/11})=O(n^{1.364})$
to $O^*(n^{61/45})=O(n^{1.356})$.

The same improvement holds for the combinatorial complexity of 
$m$ distinct faces in an arrangement of $n$ circles (or parabolas) by adaptation of \cite[Theorem 4.5]{AgarwalAS03}.
\paragraph{$k$-Levels.}
Another well-known problem in combinatorial geometry is bounding the combinatorial complexity of the \emph{$k$-level} in an arrangement of $n$ lines in the plane (which is equivalent to the \emph{$k$-set} problem).  
Dey~\cite{Dey98} proved an $O(nk^{1/3})$ upper bound for lines (or pseudolines), and an improvement has recently been announced by OpenAI~\cite{OpenAI26kset}.

The best upper bound to date on the complexity of the $k$-level of $n$ parabolas in the plane is $\OO(nk^{1/2})$~\cite{Chan05,Chan08a}.
Chan's work~\cite{Chan05} essentially implies
an $\OO(nk^{\rho/3})$ upper bound in terms of the cutting exponent $\rho$
(specifically, see \cite[proof of Theorem 5.2]{Chan05}, which originally addressed the special case of pairwise-intersecting pseudoparabolas but generalizes to any curve family with cutting exponent $\rho<3/2$).
We have thus improved the previous, two-decade-old bound of $\OO(nk^{1/2})$ to
$\OOO(nk^{13/27}) = \OOO(nk^{0.4815})$.
(Chan's subsequent paper \cite{Chan08a} described a further improvement to $\OO(nk^{\rho/3-\delta})$ when $\rho<3/2$, for some tiny, unspecified constant $\delta>0$.)

\paragraph{Parametric and kinetic minimum spanning trees.}
Another application is to \emph{parametric and kinetic minimum spanning trees (MSTs)}.
Chan \cite[proof of Corollary 8.4]{Chan03} (building on Dey's work \cite{Dey98}) essentially showed that the number of combinatorial changes to a parametric MST for a graph with $m$ edges, where the weight of each edge is a quadratic function of time,
is $\OO(m^{2(\rho+1)/3})$.
By our new bound on $\rho$, this is $O^*(m^{44/27}) = O(m^{1.63})$.

By \cite[proof of Corollary 8.5]{Chan03} (building on prior work by Katoh, Tokuyama, and Iwano \cite{KatohTI95}), the number of combinatorial changes to the Euclidean MST for $n$ linearly moving points in a constant dimension
is $\OO(n^{1+2(\rho+1)/3})$.  (Note that the square of the Euclidean distance of two linearly moving points is a quadratic function over time.)
By our new bound on $\rho$, this is $\OOO(n^{71/27}) = O(n^{2.63})$.

\paragraph{Range stabbing data structures.}
The problem of cutting circles into pseudosegments has applications to 
geometric data structures and semialgebraic range searching in the plane.
For example, from Chan, Cheng, and Zheng's work \cite{ChanCZ24},
there exists a data structure for circular range stabbing
(store $n$ disks in the plane so that we can quickly count the number of disks containing a query point)
that uses $S$ space and has the following query time:
\[
Q(n,S)=
\begin{cases}
\OOO\!\left(
n^{\frac{7\rho-6}{6(\rho-1)}}/
S^{\frac{3\rho-2}{6(\rho-1)}}
\right)
& \mbox{if}\ n\le S\le n^\rho,\\
\OOO(n/\sqrt S)
& \mbox{if}\ n^\rho\le S\le n^2.
\end{cases}
\]
In particular, there is a data structure with space $O^*(n^{61/45}) < O(n^{1.356})$
and query time $O^*(n^{16/45}) < O(n^{0.356})$.
(This does not address preprocessing time, since we need an algorithm to construct the cuts.  However, an efficient preprocessing algorithm is likely possible 
with more work, e.g., by adapting a recent approach of Agarwal, Ezra, and Sharir \cite{AgarwalES26}.)
\emph{Biclique cover} complexity of incidence graphs (e.g., see~\cite{AgarwalES26biclique}) is closely related to range searching data structures, and these results should imply new biclique cover bounds as well.

\PAPER{
{\small
\bibliographystyle{alphaurl}
\bibliography{ref}
}
}

\LIPICSv{
\bibliographystyle{plainurl}
\bibliography{ref}
}

\appendix

\section{Proofs of Preliminary Facts}

\paragraph{Proof of Fact~\ref{fact:2param}:}

Decompose the surface $\tau$ into $O(q^2)$ disjoint cells such that
each cell contains at most $n_R/q^2$ red points of $\phi(R)$ and
the interior of each cell 
intersects at most $n_B/q$ blue surfaces of $\psi(B)$.
This follows by standard cutting constructions~\cite{ClarksonS89,ChazelleF90} (and does not require more
advanced polynomial partitioning techniques).

For each cell $\gamma$, let $R_\gamma$ be the set of all red curves $r\in R$
such that $\phi(r)\in\gamma$, and
let $B^+_\gamma$ be the set of all blue curves $b\in B$
such that $\psi(b)$ is above the interior of $\gamma$.
By Fact~\ref{fact:pairwise:intersect},
the number of lenses of $\Lambda$ defined by $R_\gamma$ and
$B^+_\gamma$ is at most $O(n_R^{2/3}n_B^{2/3} + n_R + n_B)$.  

Let $B_\gamma$ be the set of all blue curves $b\in B$
such that $\psi(b)$ intersects the interior of $\gamma$.
We can recursively bound the number of lenses of $\Lambda$ defined by
$R_\gamma$ and $B_\gamma$.

Let $f(n_R,n_B)$ denote the maximum number of lenses of $\Lambda$ for
$n_R$ red parabolas and $n_B$ blue parabolas.  Then
\[ f(n_R,n_B)\ \le\ O(q^2)\cdot \big(f(n_R/q^2,n_B/q) + O(n_R^{2/3}n_B^{2/3} + n_R+n_B)\big).
\]
For the base case, $f(n_R,n_B) \le O(n_B + n_B^{2/3}n_R)$ by Fact~\ref{fact:K34} and Fact~\ref{fact:K2c}.

Recurse for $\ell$ levels and let $Q=q^\ell$.  For a sufficiently large
constant $q$, we obtain
\begin{eqnarray*}
f(n_R,n_B) &\le& \OO((Q^2 f(n_R/Q^2,n_B/Q) + n_R^{2/3}n_B^{2/3} + n_R+n_BQ)\cdot Q^\eps)\\
&\le & \OO(( Q^2(n_B/Q + (n_B/Q)^{2/3}n_R/Q^2) + n_R^{2/3}n_B^{2/3} + n_R+n_BQ)\cdot Q^\eps).
\end{eqnarray*}
The result follows by setting $Q=n_R^{3/5}/n_B^{1/5}+1$.
(The term $n_R^{2/3}n_B^{2/3}$ does not dominate.)
\qed

\paragraph{Proof of Fact~\ref{fact:triangle}:}
We consider the case when each $W(b)$ is the intersection 
of $\ell$ halfplanes $h_1(b),\ldots,h_\ell(b)$, and let
$f_\ell(n_R,n_B)$ be the best bound in this case.  The original problem
is to bound $f_3(n_R,n_B)$.

Decompose $\R^2$ into $O(q^2)$ disjoint cells such that
each cell contains at most $n_R/q^2$ red points of $\phi(R)$ and
the interior of the cell intersects at most $n_B/q$ of the bounding lines of $h_\ell(B)$.
This follows by standard cutting constructions~\cite{ClarksonS89,ChazelleF90}.

For each cell $\gamma$, let $R_\gamma$ be the set of all red curves $r\in R$
such that $\phi(r)\in\gamma$, and
let $B^+_\gamma$ be the set of all blue curves $b\in B$
such that $h_\ell(b)$ contains $\gamma$.
The number of lenses of $\Lambda$ defined by $R_\gamma$ and
$B^+_\gamma$ is at most $f_{\ell-1}(n_R,n_B)$ by induction (since we can ignore the halfplanes $h_\ell(b)$
for each $b\in B^+_\gamma$).

Let $B_\gamma$ be the set of all blue curves $b\in B$
such that $h_\ell(b)$ intersects the interior of $\gamma$.
We can recursively bound the number of lenses of $\Lambda$ defined by
$R_\gamma$ and $B_\gamma$.
This gives
\[  f_\ell(n_R,n_B)\ \le\ O(q^2)\cdot \big(f_\ell(n_R/q^2,n_B/q) + f_{\ell-1}(n_R,n_B)\big).
\]

Next, decompose $\R^2$ into $\OO(q^2)$ disjoint cells such that
each cell contains at most $n_B/q^2$ dual points to the blue bounding lines of $h_\ell(B)$
and the interior of the cell intersects at most $n_R/q$ dual lines to the red points of $\phi(R)$.
By a similar argument,
\[  f_\ell(n_R,n_B)\ \le\ O(q^2)\cdot \big(f_\ell(n_R/q,n_B/q^2) + f_{\ell-1}(n_R,n_B)\big).
\]

For the base cases, we have $f_\ell(1,n_B) = O(n_B)$, $f_\ell(n_R,1)=O(n_R)$, and
$f_0(n_R,n_B)=\OOO(n_R^{2/3}n_B^{2/3}+n_R+n_B)$ by Fact~\ref{fact:pairwise:intersect}.

For a sufficiently large constant $q$, the second recurrence implies that
$f_\ell(n_R,n_B) = \OOO((n_R^2+n_B)\cdot (n_Rn_B)^{O(\eps)})$ by induction on $\ell$.
The first recurrence then implies that 
\begin{eqnarray*}
f_\ell(n_R,n_B) &\le& \OO((Q^2 f_\ell(n_R/Q^2,n_B/Q) + n_R^{2/3}n_B^{2/3} + n_R+n_BQ)\cdot Q^{O(\eps)})\\
&\le & \OO(( Q^2((n_R/Q^2)^2+ n_B/Q) + n_R^{2/3}n_B^{2/3} + n_R+n_BQ)\cdot Q^{O(\eps)})
\end{eqnarray*}
by induction on $\ell$.
Setting $Q=n_R^{2/3}/n_B^{1/3}+1$
yields $f_\ell(n_R,n_B)=\OOO((n_R^{2/3}n_B^{2/3}+n_R+n_B)\cdot (n_Rn_B)^{O(\eps)})$.
\qed

\end{document}